\documentclass[preprint,12pt]{elsarticle}

\usepackage[top=1in,bottom=1in,left=1in,right=1in]{geometry}

\usepackage{amssymb}
\usepackage{amsmath}
\usepackage{mathtools}
\usepackage{bm}

\usepackage{graphicx}
\usepackage{subfigure}
\usepackage{float}
\usepackage{booktabs}
\usepackage{adjustbox}
\usepackage{multirow}

\usepackage{xcolor}
\usepackage{hyperref}
\hypersetup{colorlinks=true,linkcolor=blue,citecolor=blue,urlcolor=blue}

\newtheorem{remark}{Remark}

\newcommand{\R}{\mathbb{R}}
\newcommand{\E}{\mathbb{E}}
\newcommand{\G}{\mathcal{G}}
\newcommand{\Y}{\mathcal{Y}}
\newcommand{\norm}[1]{\left\lVert#1\right\rVert}

\biboptions{sort&compress}

\myfooterfont{\normalfont\footnotesize}
\myfooter[C]{This paper has been accepted by Notices of the International Congress of Chinese Mathematicians.}

\begin{document}

\begin{frontmatter}

\title{Operator Approximation Methods for Nonlinear Filtering}

\author[inst1]{Xiaopei Jiao\fnref{fn1}}
\fntext[fn1]{E-mail: \texttt{jiaoxiaopei@cnu.edu.cn}}

\address[inst1]{Capital Normal University, Beijing, China}

\begin{abstract}
	Nonlinear filtering plays a fundamental role in state estimation
	of dynamical systems, with applications in aerospace engineering,
	radar tracking, navigation, and weather prediction.
	A central computational challenge in continuous-time nonlinear
	filtering is the efficient prediction of conditional densities,
	which involves solving the forward Kolmogorov equation (FKE).
	In this article, we review three recent computational approaches
	within the Yau--Yau filtering framework from the perspective of
	forward evolution operator approximation.
	The deep generalized Legendre--Galerkin filter (DGLG) combines
	spectral basis functions with physics-informed neural networks,
	while the extended direct method (EDM) constructs fundamental
	kernel approximations for certain classes of nonlinear systems.
	We further introduce the neural operator filter (NOF) framework, which
	directly learns the evolution map between density functions
	using a Fourier neural operator.
	These approaches provide different representations of the
	forward evolution operator, offering efficient alternatives
	to conventional PDE-based filtering schemes.
	Their accuracy and computational efficiency are illustrated
	through representative numerical experiments in comparison with conventional methods, including extended Kalman, particle, and spectral filtering methods.
\end{abstract}

\end{frontmatter}

\section{Introduction}
\label{sec:intro}
Estimating the hidden state of a dynamical system from a stream of noisy measurements is one of the classical challenges of applied mathematics, with deep roots in target tracking, navigation, robotics, and advanced control \cite{li2004survey,yau2024principles}.
In the early 1960s, Kalman and Bucy showed that for linear Gaussian systems the optimal estimator admits a finite-dimensional recursive representation \cite{kalman1960new}.
For nonlinear systems, such finite-dimensional closure is generally unavailable.
The minimum mean-square error estimate is the conditional expectation given the observation history, while the conditional density describes the full state uncertainty.

The unnormalized conditional density \(\sigma(t,x)\) satisfies the Duncan--Mortensen--Zakai (DMZ) equation~\cite{duncan1967probability}, a linear stochastic partial differential equation (SPDE). Although linear in the unnormalized density, the DMZ equation generally evolves in an infinite-dimensional function space. Explicit finite-dimensional filters are known only for special classes of models, including the linear Gaussian and Ben\v{e}s cases~\cite{benevs1981exact}; numerical approximation is therefore essential for general systems.

Over the past six decades, researchers have developed several families of
optimal and approximate nonlinear filters.
\textbf{(i) Kalman-based extensions.}
Methods such as the extended Kalman filter (EKF), unscented Kalman
filter (UKF), and ensemble Kalman filter (EnKF) rely on Gaussian
approximations or Kalman-type recursive structures~\cite{yau2024principles}. They are computationally efficient but
may become inaccurate or unstable for strongly nonlinear systems.
\textbf{(ii) Particle filters.}
Particle filters and their feedback-controlled variants
\cite{gordon1993novel,yang2013feedback} approximate conditional
distributions using weighted Monte Carlo samples, allowing
non-Gaussian and multimodal densities to be represented, but
often suffer from particle degeneracy and high computational costs.
\textbf{(iii) Direct PDE-based filters.}
These methods aim to compute the optimal conditional distribution by solving
the underlying filtering equations. A representative approach
is the Yau--Yau filter (YYF)~\cite{yau2008real} involving Forward Kolmogorov equation calculation. Several extensions have been made, based on direct method~\cite{feng2026extended}, Proper orthogonal decomposition~\cite{wang2019proper}, and practical application in satellite attitude determination~\cite{ma2026continuous}.
\textbf{(iv) Finite-dimensional filters.}
Based on the estimation algebra approach initiated by Brockett
and Mitter, this direction seeks exact finite-dimensional recursive representations of nonlinear filters through the structure of Lie algebras
\cite{jiao2020new,jiao2025weak,jiao2024finite}.
Such representations are mathematically elegant but require
restrictive algebraic conditions.
\textbf{(v) Deep learning-based filters.}
Examples include deep filtering~\cite{qian2023deep},
KalmanNet for learning filtering gains
\cite{revach2022kalmannet}, reinforcement learning-based state estimators~\cite{yin2022approximate}, and recurrent neural network-based filters~\cite{chen2024uniform}. These methods typically learn state estimates, gains, or other recursive quantities.

To reduce the computational cost of the Yau--Yau filtering framework,
we review three recent approaches based on the approximation of the
forward evolution operator. The first is the deep generalized
Legendre--Galerkin filter (DGLG)~\cite{shi2024dglg}, which combines
generalized Legendre basis functions with physics-informed neural
networks (PINNs)~\cite{raissi2019physics} to approximate the solutions
of the forward Kolmogorov equation. The resulting neural basis
functions are computed offline and combined through online projection
to update the conditional density. The second is the extended direct
method (EDM)~\cite{jiao2026extended}, which avoids basis expansions
by constructing an explicit or asymptotic fundamental kernel for
certain classes of nonlinear systems. Both methods accelerate the
prediction step of Yau--Yau filtering, but rely on either a prescribed
finite-dimensional basis or specific structural conditions for the
kernel representation.

More generally, the neural operator filter (NOF)
~\cite{jiao2026neural} provides a unified operator-learning
framework for nonlinear filtering. Instead of approximating
individual basis functions or constructing an explicit fundamental
kernel, NOF directly learns the forward evolution map between density
functions using a Fourier neural operator (FNO). Once trained offline,
the learned operator can be repeatedly applied to updated conditional
densities without solving the underlying PDE or performing online
basis projection. This approach retains the recursive structure of
Yau--Yau filtering while providing a flexible approximation of the
evolution operator on a class of density functions.

The structure of this paper is listed as follows. We shall introduce the basic formulation of the nonlinear filter, especially the optimal filter methodology, in Section 2. In Section 3, we present the design of a deep filter based on generalized Legendre-Galerkin polynomials. Following on this, fundamental kernel based filter is introduced as a basis-free classical filtering. Section 5 shall review a general deep neural operator inspired framework named neural operator filter. Finally the paper will end up with the conclusion.

\section{Nonlinear Filtering and the Forward Evolution Operator}
We consider the continuous-time signal--observation system
\begin{equation}\label{system}
	\begin{aligned}
		d x_t &= f(x_t)\,dt+\Gamma\,dw_t,\\
		d y_t &= h(x_t)\,dt+dv_t,
	\end{aligned}
\end{equation}
where $x_t\in\R^n$, $y_t\in\R^m$, and $w_t$ and $v_t$ are independent Brownian motions with increment covariance matrices $Q\,dt$ and $S\,dt$, respectively. We assume $S$ is positive definite and, for the formulas below, $\Gamma Q\Gamma^\top=I_n$. The conditional density of $x_t$ given the observation sigma-field $\Y_t=\sigma(y_s:0\le s\le t)$ is denoted by $p(t,x)$, while $\sigma(t,x)$ denotes its unnormalized counterpart. In particular, the optimal mean-square state estimate is $\E[x_t\mid\Y_t]=\int_{\R^n}x\,p(t,x)\,dx$.

The Duncan--Mortensen--Zakai equation governs $\sigma(t,x)$ and can be transformed into a pathwise deterministic equation through the change of variables
\[
u(t,x)=\exp\!\bigl(-h(x)^\top S^{-1}y_t\bigr)\,\sigma(t,x).
\]
The Yau--Yau construction separates this evolution into a deterministic prediction step and an observation-dependent correction. Let $\mathcal L$ be the forward generator of the state process, and define the prediction generator $\mathcal A$ by
\begin{equation}\label{eq:generator}
	\begin{aligned}
		\mathcal L\phi&=\tfrac12\Delta_x\phi-\nabla\!\cdot(f\phi),\\
		\mathcal A\phi&=\mathcal L\phi-\tfrac12 h(x)^\top S^{-1}h(x)\,\phi.
	\end{aligned}
\end{equation}
Here $\Delta_x$ denotes the spatial Laplacian. For a uniform observation partition $\tau_k=k\delta$ ($k=0,\ldots,N$), the prediction equation on each interval is
\begin{equation}\label{eq:FKE}
	\partial_t\widetilde u_{k+1}(t,x)=\mathcal A\widetilde u_{k+1}(t,x),\quad
	t\in[\tau_k,\tau_{k+1}],\qquad
	\widetilde u_{k+1}(\tau_k,x)=\phi_k(x),
\end{equation}
where $\phi_k$ is the unnormalized density after the observation update at $\tau_k$. With $\Delta y_k=y_{\tau_{k+1}}-y_{\tau_k}$, the next update is
\begin{equation}\label{eq:observation-update}
	\phi_{k+1}(x)=\exp\!\bigl(h(x)^\top S^{-1}\Delta y_k\bigr)\,
	\widetilde u_{k+1}(\tau_{k+1},x).
\end{equation}
The initial condition is $\phi_0=p(0,\cdot)$, up to an irrelevant normalization constant. 

The importance of Forward Kolmogorov equation is that it is \emph{linear} and, more importantly, \emph{independent of the observation data}. Thus, the main evolution equation can be solved in advance, before any observations are received. The role of the incoming data is shifted to the update of the initial condition at each observation time.

This leads naturally to an offline-online computational strategy. Offline, one solves or approximates the observation-independent equation (\ref{eq:FKE}). Online stage, new incoming observation will be used to update the terminal density at the last interval, which will be exactly the initial density for the next time interval. In such a step, only the multiplication operation of a matrix is involved, so the complete process becomes suitable for real-time implementation.

In practical filtering problems, one works over a finite time interval \([0, T]\). It is therefore natural to restrict attention to a bounded computational domain $\Omega=[a,b]^n$
large enough to contain the effective support of the state density during the filtering process.

\section{Deep Generalized Legendre-Galerkin filter}

\subsection{Generalized orthogonal basis evolution}

In this part, we explain how the forward Kolmogorov equation can be solved efficiently when its initial condition changes from one observation interval to the next. Using the operators $\mathcal L$ and $\mathcal A$ defined in Section~2, the equation takes the compact form
\begin{equation}\label{eq-fke-compact}
    \partial_t \rho=\mathcal A\rho,
    \qquad
    \rho(x,0)=\psi(x).
\end{equation}
Here \(\psi\) denotes the initial density. The main point is that the operator \(\mathcal A\) is fixed: it does not change when a new observation arrives. What changes from step to step is only the initial density.

This simple observation suggests a useful computational strategy. Instead of solving the FKE from scratch for every new initial condition, we first decompose the initial density into a finite number of basis functions:
\begin{equation}\label{eq-initial-density-expansion}
    \psi(x)
    \approx
    \sum_{\|\mathbf k\|_\infty\le M}
    w_{\mathbf k}\Phi_{\mathbf k}(x).
\end{equation}
The coefficients \(w_{\mathbf k}\) describe the particular initial density at the current observation time. The basis functions \(\Phi_{\mathbf k}\), on the other hand, are fixed once and for all.

Now let \(v_{\mathbf k}(x,t)\) be the solution of the same FKE starting from the basis function \(\Phi_{\mathbf k}\):
\begin{equation}\label{eq-basis-evolution}
    \partial_t v_{\mathbf k}
    =
    \mathcal A v_{\mathbf k},
    \qquad
    v_{\mathbf k}(x,0)=\Phi_{\mathbf k}(x).
\end{equation}
By linearity, the solution corresponding to the initial density \(\psi\) is approximated by the same linear combination after evolution:
\begin{equation}\label{eq-linear-combination-solution}
    \rho(x,t)
    \approx
    \sum_{\|\mathbf k\|_\infty\le M}
    w_{\mathbf k}v_{\mathbf k}(x,t).
\end{equation}

This is the essential idea. The time evolution of the basis functions can be computed offline, for example, by a neural-network solver. During the online filtering procedure, when a new observation arrives, one only needs to recompute the coefficients \(w_{\mathbf k}\) of the new initial density. The expensive part of the computation has already been done.

In the filtering setting, this procedure is repeated on each observation interval. Suppose the updated initial density at time \(\tau_{i-1}\) is \(\psi_i\). We write
\begin{equation}\label{eq-stepwise-density-expansion}
    \psi_i(x)
    \approx
    \sum_{\|\mathbf k\|_\infty\le M}
    w_{\mathbf k}^{(i)}\Phi_{\mathbf k}(x).
\end{equation}
Then for \(\tau_{i-1}\le t<\tau_i\),
\begin{equation}\label{eq-stepwise-fke-solution}
    \rho_i(x,t)
    \approx
    \sum_{\|\mathbf k\|_\infty\le M}
    w_{\mathbf k}^{(i)}
    v_{\mathbf k}(x,t-\tau_{i-1}).
\end{equation}
Thus, the online computation is reduced to updating the coefficients \(w_{\mathbf k}^{(i)}\), while the evolved basis functions \(v_{\mathbf k}\) are reused at every step.

It remains to choose a basis that reflects the qualitative behavior of the density. Since the filtering density is considered on a bounded computational interval, it is natural to use basis functions that vanish at the boundary. For this reason, we use the generalized Legendre polynomials. In one dimension, they are given by
\begin{equation}\label{eq-glp-definition}
    \Phi_k(x)
    =
    c_k\bigl(\varphi_k(x)-\varphi_{k+2}(x)\bigr),
    \qquad
    c_k=\frac{1}{\sqrt{4k+6}},
\end{equation}
where \(\varphi_k\) is the usual Legendre polynomial of degree \(k\). Since Legendre polynomials satisfy $ \varphi_k(\pm1)=\varphi_{k+2}(\pm1)$, the generalized Legendre polynomial satisfies $\Phi_k(-1)=\Phi_k(1)=0$. This boundary-vanishing property makes the basis particularly suitable for approximating densities supported on a bounded interval.

In higher dimensions, one takes tensor products of the one-dimensional basis functions. For a general interval \([a,b]\), the basis is obtained from the one on \([-1,1]\) by the affine change of variables $x\mapsto \frac{2x-(a+b)}{b-a}$. Therefore, the discussion may be carried out on \([-1,1]\) without loss of generality. The resulting method has a clear offline-online structure: precompute the FKE evolution of the basis functions, and then update only the expansion coefficients as new observations arrive. This is precisely what makes real-time filtering feasible.

\begin{remark}
We notice that the main bottleneck of utilizing the basis function evolution method is the flexibility of selections and computation of subsystem (\ref{eq-basis-evolution}). For the former issue, there is no universal rule to guide the selection, but this can be handled depending on specific problems. For the latter issue, it will motivate us to develop an approximate method utilizing the powerful representation ability of a neural network.
\end{remark}

\subsection{Multi-output Deep Galerkin filter based on neural library}

The previous discussion reduces the online filtering problem to the knowledge of the evolved basis functions \(v_{\mathbf k}\). The remaining question is how to compute these functions efficiently. Instead of using a traditional mesh-based PDE solver, we approximate them by physics-informed neural networks. We approximate \(v_{\mathbf k}\) defined in (\ref{eq-basis-evolution}) by a neural network
\begin{equation}\label{eq-pinn-surrogate}
    v_{\mathbf k}(x,t)
    \approx
    \widehat v_{\mathbf k}(x,t;\theta_{\mathbf k}),
\end{equation}
whose input is the space-time variable \((x,t)\) and whose output is the predicted  evolved density. $\theta_{\mathbf k}$ denotes neural network parameters for $\mathbf k$-th basis function.  The network is not trained on labeled solution data. Instead, it is trained by enforcing the differential equation itself. Using automatic differentiation, we compute the residual
\begin{equation}\label{eq-pinn-residual}
    \mathcal R_{\mathbf k}(x,t;\theta_{\mathbf k})
    =
    \partial_t \widehat v_{\mathbf k}(x,t;\theta_{\mathbf k})
    -
    \mathcal A \widehat v_{\mathbf k}(x,t;\theta_{\mathbf k}).
\end{equation}
The parameters \(\theta_{\mathbf k}\) are chosen so that this residual is small inside the space-time domain, while the network also matches the initial condition and the prescribed boundary behavior. A typical PINN loss takes the form
\begin{equation}\label{eq-pinn-loss}
    \mathcal J_{\mathbf k}(\theta_{\mathbf k})
    =
    \lambda_{\mathrm{PDE}}\mathcal J_{\mathrm{PDE}}
    +
    \lambda_{\mathrm{IC}}\mathcal J_{\mathrm{IC}}
    +
    \lambda_{\mathrm{BC}}\mathcal J_{\mathrm{BC}},
\end{equation}
where
\begin{equation}\label{eq-pde-loss}
    \mathcal J_{\mathrm{PDE}}
    =
    \frac1{N_r}
    \sum_{m=1}^{N_r}
    \left|
    \mathcal R_{\mathbf k}(x_r^m,t_r^m;\theta_{\mathbf k})
    \right|^2,
\end{equation}
and
\begin{equation}\label{eq-ic-loss}
    \mathcal J_{\mathrm{IC}}
    =
    \frac1{N_0}
    \sum_{m=1}^{N_0}
    \left|
    \widehat v_{\mathbf k}(x_0^m,0;\theta_{\mathbf k})
    -
    \Phi_{\mathbf k}(x_0^m)
    \right|^2.
\end{equation}
Here \((x_r^m,t_r^m)\) are interior collocation points, while \(x_0^m\) are sampled from the initial-time slice. The term \(\mathcal J_{\mathrm{BC}}\) enforces the boundary condition on \(\partial\Omega\), which will vanish in the Cauchy initial value problem.

After training, each network \(\widehat v_{\mathbf k}\) becomes a neural surrogate for the FKE evolution of the basis function \(\Phi_{\mathbf k}\). These surrogates are computed once in the offline stage and stored as a neural library:
\begin{equation}\label{eq-neural-library}
    \mathcal N_M
    =
    \left\{
    \widehat v_{\mathbf k}(x,t;\theta_{\mathbf k})
    :
    \|\mathbf k\|_\infty\le M
    \right\}.
\end{equation}
Then, when a new initial density \(\psi\) appears, no new PINN has to be trained. One only projects \(\psi\) onto the basis,$\psi(x)\approx
    \sum_{\|\mathbf k\|_\infty\le M}
    w_{\mathbf k}\Phi_{\mathbf k}(x)$ and evaluates
\begin{equation}\label{eq-pinn-linear-combination}
    \widehat \rho(x,t)
    =
    \sum_{\|\mathbf k\|_\infty\le M}
    w_{\mathbf k}
    \widehat v_{\mathbf k}(x,t;\theta_{\mathbf k}).
\end{equation}
Thus, the PINN is used only to learn the reusable building blocks of the FKE flow. The online step is reduced to two inexpensive operations: projection of the current density onto the basis, and evaluation of a finite linear combination of already trained neural library.

We shall train a single multi-output network
\begin{equation}\label{eq-multi-output-network}
    \widehat V(x,t;\theta)
    =
    \left(
    \widehat v_{\mathbf k_1}(x,t),
    \ldots,
    \widehat v_{\mathbf k_J}(x,t)
    \right),
\end{equation}
where $J=\#\{\mathbf k:\|\mathbf k\|_\infty\le M\}$. In this version, the network shares hidden layers across all basis functions and produces all evolved basis functions simultaneously. This can be more efficient than training one network for each \(\mathbf k\), especially when the number of basis functions is large. The loss is then summed over all basis indices:
\begin{equation}\label{eq-multi-output-loss}
    \mathcal J(\theta)
    =
    \sum_{\|\mathbf k\|_\infty\le M}
    \mathcal J_{\mathbf k}(\theta).
\end{equation}

This multi-output formulation emphasizes the main computational advantage: the neural network learns the action of the fixed FKE operator on a finite-dimensional basis space. Once this action has been learned and stored in the neural library, the filter can respond to changing initial densities without repeatedly solving the PDE.

\begin{table}[!hbt]\small
\centering
\begin{tabular}{ccccc}
\hline
Algorithms & DGLG & SM & EKF &PF \\
\hline
MT  &0.1407 &0.428 &0.004 &0.2875 \\
MMSE &0.1823 &0.1798 &0.3151 &0.2762 \\
\hline
\end{tabular}
\caption{\label{ex1_table} Performance of all simulated algorithms in 1D highly oscillatory filter.}
\end{table}
\begin{figure}[!hbt]
\centering
\includegraphics[width=3.0in]{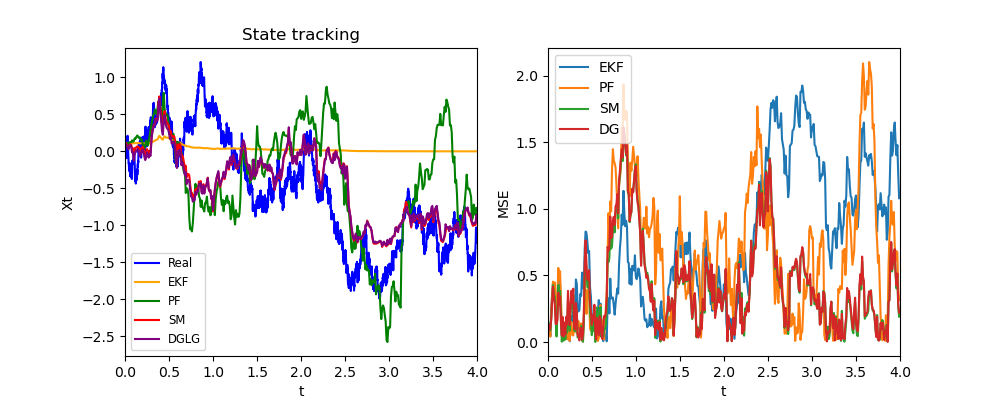}
\includegraphics[width=2in]{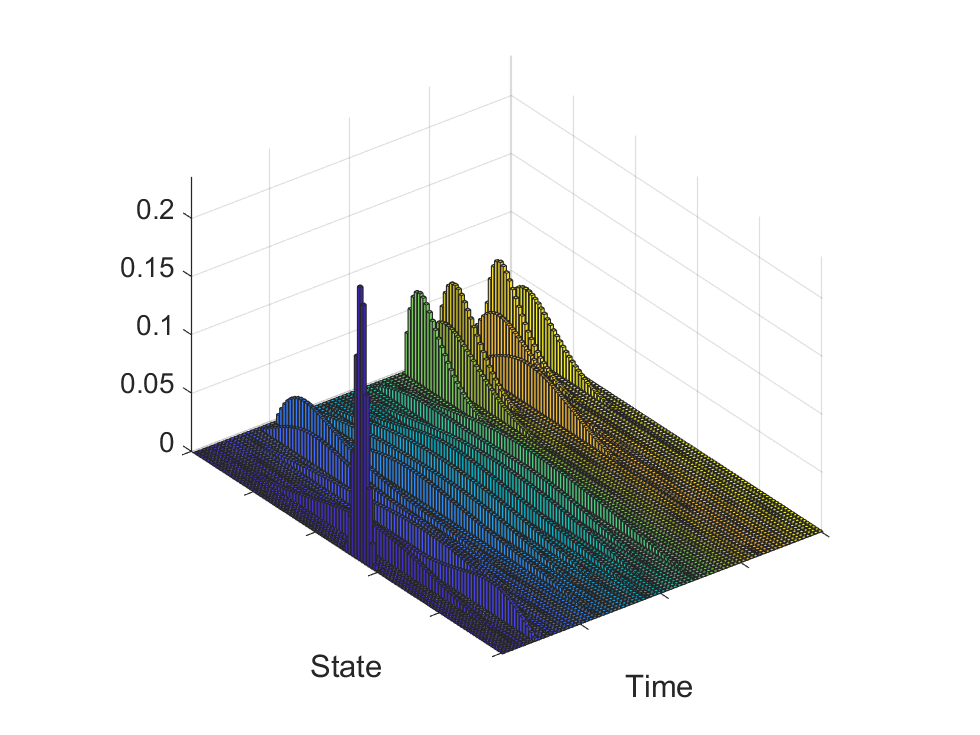}
\caption{Performance of several typical algorithms on 1D filtering. On the left, state tracking and corresponding MSE on repeated 20 trials are shown. Right subfigure shows the evolution of conditional distribution.}
\label{1D_sin_state}
\end{figure}
The results of state tracking are shown in Table \ref{ex1_table} and Fig. \ref{1D_sin_state}. In terms of Mean of Mean Squared Error (MMSE), it can be found that DGLG and SM algorithms both attain the most accurate result, which is lower than EKF by 42\% and than PF by 34\%. According to the MT result, we shall find that DGLG achieves the lowest computational time among the three methods DGLG, SM, and PF, in which computational time is lower than SM by 67\% and PF by 51\%. Due to the nonlinear structure contained in the drift and observation, it is a moderately challenging problem to recover the real state from the corresponding observation data. The DGLG method performs best in computational time among all valid methods and keeps nearly the same high accuracy as SM for the MMSE.


\section{Fundamental kernel based filter}
Even though the previous deep basis function method significantly accelerated the filtering process, dependency on basis functions still faces several limitations. For example, the proper selection of a basis will have no principle in a general sense. The number of basis will inevitably have an exponential growth rate when the dimension of the problem increases, which will lead to the so-called ``curse of dimensionality". The accuracy of the numerical solver strongly depends on the number of basis functions, but a large number will cause a heavier computational complexity in solving all subsystems. 

To weaken the preceding issue, we propose to make a direct approximation for the fundamental kernel which avoiding exactly the appearance of basis functions. This approach inherently extends the traditional direct method application scope so that it is called ``Extended Direct Method (EDM)". In what follows, we assume \(G(x)=I_n\), the drift has the form
\[
    f(x)=Lx+l+\nabla\tilde\phi(x).
\]

A key link between nonlinear filtering and Kolmogorov-type equations was established by Yau and Yau \cite{yau2004nonlinear}. For the Yau filtering system, they showed that a reversible change of variables,
\[
    \tilde u_k(t,x)e^{-\tilde\phi(x)}=v_k(t,\tilde x),
    \qquad
    \tilde x=B(t)x+b(t),
\]
with \(B(t)=e^{-Lt}\) and \(b(t)=-\int_0^t e^{-Ls}l ds\), converts the transformed filtering density into a time-varying Kolmogorov equation (TVKE). In this formulation, the observation data enter through the initial update at each observation time, while the evolution between observations is governed by a parabolic equation with potential \(q(t,x)\).

Further, we assume that the potential \(q(t,x)\) is a polynomial in \(x\) of degree \(m\). We focus on solving the resulting TVKE on each observation interval. Suppressing the interval index, we write
\begin{equation}\label{Schro1}
\left\{
\begin{aligned}
\frac{\partial v}{\partial t}(t,x)
&=
\frac12\Delta v(t,x)
-
\frac12 q(t,x)v(t,x),\\
v(0,x)&=v_0(x).
\end{aligned}
\right.
\end{equation}

A natural tool for this equation is its fundamental solution \(K(t,x,y)\). Since \(K\) has the singular initial behavior of a Dirac delta function, we separate the universal heat-kernel singularity:
\begin{equation}\label{kernel-factorization}
    K(t,x,y)
    =
    (2\pi t)^{-n/2}
    \exp\!\left(
        -\frac{\|x-y\|^2}{2t}
    \right)
    \phi(t,x,y).
\end{equation}
The Gaussian factor contains the singular part, while \(\phi\) is a regular correction term satisfying a linear parabolic equation.

Under the polynomial assumption, \(q(t,x)\) has a time expansion
\[
    q(t,x)=q_0(x)+\sum_{r\ge 1}q_r(x)t^r,
\]
where each \(q_r\) has degree at most \(m\). We then look for an asymptotic expansion
\[
    \phi(t,x,y)
    =
    1+\sum_{k\ge 1}\phi_k(x,y)t^k,
    \qquad
    \phi_k(x,y)
    =
    \sum_{|\alpha|\le km}
    \phi_{k\alpha}(y)(x-y)^\alpha.
\]
This gives the short-term representation
\begin{equation}\label{K_formula2}
\begin{aligned}
    K(t,x,y)
    &=
    (2\pi t)^{-n/2}
    \exp\!\left(
        -\frac{\|x-y\|^2}{2t}
    \right)  \\
    &\quad \times
    \left(
    1+
    \sum_{k\ge 1}
    \sum_{|\alpha|\le km}
    \phi_{k\alpha}(y)(x-y)^\alpha t^k
    \right).
\end{aligned}
\end{equation}

In particular, the first-order approximation is
\begin{equation}\label{1st_Order_FS}
\begin{aligned}
K(t,x,y)
&=
(2\pi t)^{-n/2}
\exp\!\left(
-\frac{\|x-y\|^2}{2t}
\right) \\
&\quad \times
\left(
1+
\sum_{|\alpha|\le m}
\frac{q_{0\alpha}(y)}{|\alpha|+1}
(x-y)^\alpha t
+
\mathcal O(t^2)
\right).
\end{aligned}
\end{equation}

Thus, the short-time behavior of the TVKE is captured by a Gaussian kernel multiplied by an explicit correction factor. Once this kernel is available, the solution is obtained by convolution with the initial density. Combined with the reversible transformation back to the filtering variables, this yields a real-time filtering procedure. Since the approach extends the classical Direct Method, we refer to it as the \emph{Extended Direct Method}.

\begin{figure}[!hbt]
\centering
\subfigure[]
{\includegraphics[width=3.5in]{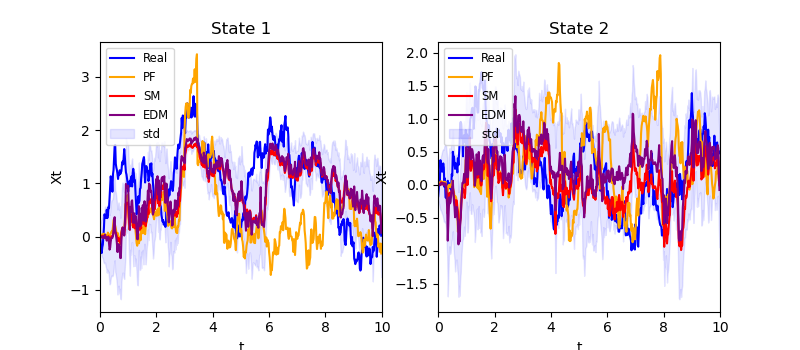}}\\
\subfigure[]
{\includegraphics[width=3.5in]{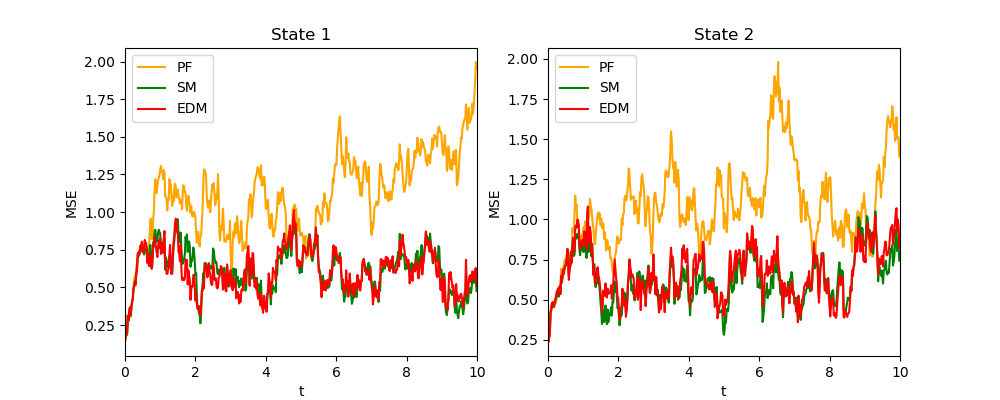}}
\caption{State track with 1 STD (a) and mean square error (b) in 2D cubic filter. The left and right columns represent corresponding values on the first state variable and the second one, respectively.
}\label{ex3_plot}
\end{figure}

The nonlinear property in the 2D cubic sensor filter arises from the observation terms with cubic polynomials, making it a typically challenging 2D filter. Simulation results for state tracking and the mean square errors of different filter algorithms are shown in Fig. \ref{ex3_plot}. In the upper two subfigures of Fig. \ref{ex3_plot}, EKF fails to provide effective estimates for the true state on both state dimensions $x_1$ and $x_2$. The PF provides a reasonable estimate for state $x_2$, while the estimation error in state $x_1$ is relatively large, meaning the PF can only capture partial useful information. Regarding the MMSE shown in Table \ref{ex3_table}, SM achieves the lowest MMSE among the compared methods, with an MMSE lower than that of PF by 54\%. Our newly proposed algorithm, EDM, not only approaches the optimal estimation provided by SM but also significantly reduces the computational cost compared to SM by 48.8\% and compared to PF by 45\%. In terms of precision, both SM and EDM can effectively track the true state on both dimensions.

\begin{table}[!hbt]
\centering
\begin{tabular}{cccc}
\hline
Algorithms & PF & SM & EDM \\
\hline
MT  &8.8377 &9.4968 &\textbf{4.853}\\
MMSE &0.9496 &{0.4347} &0.4538\\
\hline
\end{tabular}
\caption{\label{ex3_table} Performance of all simulated algorithms in 2D cubic sensor filter. The bold numbers represent the lowest value in terms of the two measurement metrics, MT and MMSE.}
\end{table}

\section{Neural Operator Filtering Framework}
\label{sec:nof}

Recall that Yau--Yau filtering partitions the observation interval into steps of length $\Delta$. At each step, one solves the deterministic parabolic equation
\begin{equation}\label{eq:fke}
	\partial_s u(s,x)=\mathcal Au(s,x),\qquad u(0,x)=\phi(x),
\end{equation}
with the second-order prediction operator
\begin{equation}\label{eq:L}
    \mathcal A\phi=\tfrac12\Delta_x\phi-f\cdot\nabla\phi
    -\Big(\nabla\!\cdot f+\tfrac12 h(x)^\top S^{-1}h(x)\Big)\phi.
\end{equation}
This agrees with the definition of $\mathcal A$ in Section~2.
The observation data enter through inexpensive multiplicative updates between prediction intervals. Boundary conditions may be imposed on a sufficiently large computational domain $\Omega\subset\R^n$.

Let $\G_\Delta$ be the solution operator of \eqref{eq:fke} over one interval:
\begin{equation}\label{eq:operator}
	\G_\Delta:\phi\longmapsto u(\Delta,\cdot)
\end{equation}
For a time-invariant model without any explicit dependence of time in its system functions, this is the \emph{same} operator at every observation step. Write $M_{\Delta y_k}$ for multiplication by $\exp(h(x)^\top S^{-1}\Delta y_k)$ and let $\phi_k$ denote an appropriately transformed unnormalized density. Up to the convention used for indexing the observation correction, the recursive structure is
\begin{equation}\label{eq:recursion}
	\phi_{k+1}=M_{\Delta y_k}\,\G_\Delta\phi_k,
	\qquad p_{k+1}=\frac{\phi_{k+1}}{\int\phi_{k+1}(x)\,dx}.
\end{equation}
Thus filtering alternates between a \emph{model-dependent evolution} and an \emph{observation-dependent correction}. The first is expensive but reusable; the second is simple and must be performed online. This separation, rather than a particular choice of numerical solver, is the key to what follows.

Recently, Jiao et al proposed a novel neural operator filter (NOF) architecture which will use a neural operator to solve the prediction stage of conditional density \cite{jiao2026neural}. More precisely, a neural operator maps input functions to output functions. For filtering, it approximates the prediction operator in \eqref{eq:operator}:
\begin{equation}\label{eq:nofmap}
	\G_\theta:\phi(\cdot)\longmapsto\widehat u(\Delta,\cdot),
	\qquad \G_\theta\approx\G_\Delta.
\end{equation}
The trained operator is reused repeatedly at successive prediction steps. New arriving observations at the beginning of time interval will change the input density through the update operator $M_{\Delta Y_k}$. This observation update part will remain unchanged compared to traditional Yau--Yau filtering.

The NOF implementation reported in~\cite{jiao2026neural} uses a Fourier neural operator (FNO) as underlying base model of parameterization. Each layer combines local channel mixing with a Fourier-space convolution:
\begin{equation}\label{eq:fno}
	v_{\ell+1}(x)=\rho\!\left(W_\ell v_\ell(x)+b_\ell+
	\mathcal F^{-1}\!\left(R_\ell\,\mathcal F v_\ell\right)(x)\right).
\end{equation}
Here $\rho$ is an activation function, $\mathcal F$ is the Fourier transform, and $R_\ell$ represents trainable multipliers on a truncated set of Fourier modes. Lifting and projection layers translate between the density values and internal feature channels. Truncation to selected Fourier modes allows nonlocal spatial interactions to be represented efficiently.

The training data in~\cite{jiao2026neural} consists of two groups of input--output pairs. The first consists of density pairs obtained from simulated filtering trajectories. These represent densities arising in the filtering recursion. The second consists of independently generated initial functions, sampled from a Gaussian random field, together with their numerical PDE evolutions. This second group extends the training inputs beyond the sampled filtering trajectories.

The corresponding supervised loss can be written schematically as
\begin{equation}\label{eq:loss}
	\min_\theta\left\{
	\frac1{N_{\rm filt}}\sum_{i}\norm{\G_\theta\phi_i-\G_\Delta\phi_i}_{\rm grid}^2+
	\frac1{N_{\rm rand}}\sum_j\norm{\G_\theta\eta_j-\G_\Delta\eta_j}_{\rm grid}^2
	\right\},
\end{equation}
where $\phi_i$ are filtering-generated inputs, $\eta_j$ are random-field inputs, and the reference outputs are obtained from a numerical solution of \eqref{eq:fke}. The reference outputs are computed by a numerical PDE solver.

Once trained, the operator enters the prediction--update recursion:
\begin{equation}\label{eq:nofcycle}
	\underbrace{\phi_k}_{\text{current density}}
	\xrightarrow{\;\G_\theta\;}
	\underbrace{\widehat\phi^-_{k+1}}_{\text{prediction}}
	\xrightarrow{\;M_{\Delta Y_k}\;}
	\underbrace{\widehat\phi_{k+1}}_{\text{observation update}}.
\end{equation}
Normalization then produces an approximate conditional density, from which the conditional mean or other statistics can be computed. No new PDE solve or explicit online Galerkin projection is required.

The theoretical analysis of NOF addresses three aspects: stability of the forward evolution
	operator, neural operator approximation, and error accumulation in recursive filtering. Under suitable regularity assumptions,
	the parabolic evolution is stable with respect to its initial
	data, while the one-step approximation error can be controlled
	by the operator learning, domain truncation, and spatial
	discretization errors. These estimates, together with the
	stability of observation updates, yield a finite-horizon
	error bound for the recursive NOF scheme. In particular,
	the analysis accounts for the propagation of approximation
	errors across successive filtering steps, rather than
	considering only the accuracy of a single operator evaluation.


\begin{remark}[Connections with related filtering methods]
The forward evolution operator underlying NOF also provides a unified perspective on two related filtering approaches. First, deep generalized Legendre--Galerkin filtering
	(DGLG) approximates the evolution of a
	finite set of basis functions using physics-informed neural
	networks. By linearity of the forward operator, this amounts
	to a finite-rank approximation of $\G_\Delta$ on a prescribed
	trial space, followed by online projection of the incoming
	density. Second, kernel approximation based filter exploits the fundamental kernel of the time-varying Kolmogorove equation to represent the
	evolution operator in integral form. After the corresponding change of variables,
	\[
	(\G_\Delta\phi)(x)
	=\int_{\mathbb R^n}K(\Delta,x,y)\phi(y)\,dy,
	\]
	where the kernel $K$ admits an explicit asymptotic
	representation for certain classes of nonlinear systems.
	In contrast, NOF directly learns the mapping between density
	functions without requiring a prescribed finite basis or
	an explicit kernel formula. Thus, DGLG and EDM can be viewed
	as two structured realizations of the general operator-based
	filtering framework, differing from NOF in their representation
	and approximation of the same forward evolution operator.
\end{remark}

\section{Conclusion}\label{sec:conclusion}

This article reviewed three computational approaches to nonlinear
filtering within the Yau--Yau framework, with an emphasis on the
approximation of the forward evolution operator.
The deep generalized Legendre--Galerkin filter (DGLG) combines
spectral basis functions with physics-informed neural networks
to approximate the solutions of the forward Kolmogorov equation,
while the extended direct method (EDM) employs fundamental
kernel expansions for certain classes of nonlinear systems.
Building upon these operator-based approaches, the neural operator
filter (NOF) directly learns the mapping between density functions,
without requiring explicit basis projections or kernel constructions.
All three methods retain the offline--online decomposition of
Yau--Yau filtering, reducing the computational cost of recursive
state estimation.
Their different representations can be understood within a
common forward operator approximation framework, providing
complementary approaches to efficient nonlinear filtering.

\section*{Acknowledgement}
This work is supported by the National Natural Science Foundation of China (NSFC) grant
(12501613).

\bibliographystyle{elsarticle-num}
\bibliography{references}

\end{document}